\documentclass[11pt,letterpaper]{article}
\usepackage[margin=1.02in,top=.88in,bottom=.9in]{geometry}
\usepackage{amsmath,amssymb,amsthm,mathtools,microtype,comment}
\usepackage{float,tikz}
\usetikzlibrary{arrows.meta}
\usepackage[font=small,labelfont=bf,margin=12pt]{caption}
\usepackage[colorlinks=true,linkcolor=black,citecolor=black,urlcolor=black,bookmarksnumbered=true]{hyperref}
\usepackage{enumitem}
\usepackage{titlesec}
\usepackage{fancyhdr}
\definecolor{railink}{RGB}{28,90,98}
\definecolor{railgray}{RGB}{90,96,99}
\titleformat{\section}{\large\bfseries}{\thesection}{.7em}{}
\titleformat{\subsection}{\normalsize\bfseries}{\thesubsection}{.7em}{}
\titlespacing*{\section}{0pt}{2.1ex plus 1ex minus .35ex}{1ex}
\titlespacing*{\subsection}{0pt}{1.75ex plus .6ex minus .25ex}{.7ex}
\newtheorem{theorem}{Theorem}[section]
\newtheorem{corollary}[theorem]{Corollary}
\newtheorem{lemma}[theorem]{Lemma}
\newtheorem{proposition}[theorem]{Proposition}
\theoremstyle{remark}
\newtheorem{remark}[theorem]{Remark}
\numberwithin{equation}{section}
\newcommand{\BH}{\mathrm{BH}}
\newcommand{\HD}{\mathrm{HD}}

\newcommand{\WUSF}{\mathsf{WUSF}}
\newcommand{\FUSF}{\mathsf{FUSF}}
\hypersetup{pdfauthor={Shiping Cao, Xinyi Li, Yao Yu},pdftitle={Mutual absolute continuity of free and wired uniform spanning forests}}
\begin{document}
\thispagestyle{plain}
\begin{center}
{\LARGE\bfseries Mutual absolute continuity of \\[.14em] free and wired uniform spanning forests\par}
\vspace{.7em}
{\large Shiping Cao\footnote{\raggedright Department of Mathematics, The Chinese University of Hong Kong. 
\href{mailto:spcao@math.cuhk.edu.hk}{spcao@math.cuhk.edu.hk}.
}
\qquad Xinyi Li\footnote{\raggedright Beijing International Center for Mathematical Research, Peking University. 
\href{mailto:xinyili@bicmr.pku.edu.cn}{xinyili@bicmr.pku.edu.cn}.}\qquad Yao Yu\footnote{\raggedright The University of Chicago. 
\href{mailto:yaoyu@uchicago.edu}{yaoyu@uchicago.edu}.}\par}
\end{center}
\vspace{.3em}
\begin{abstract}
A question of Benjamini, Lyons, Peres and Schramm \cite{BLPS} is whether the free and wired uniform spanning forests on an infinite network must be mutually singular whenever their laws differ. In this work, we answer this question negatively by constructing a counterexample in which the two laws are distinct and mutually absolutely continuous. A modification of the construction makes their total variation distance arbitrarily small.
\end{abstract}

\section{Introduction}\label{sec:introduction}

On an infinite connected locally finite network $G$, there are two natural ways to construct a random spanning forest as a limit of uniform spanning trees on finite networks, where each spanning tree is sampled with probability proportional to the product of its edge conductances. The free uniform spanning forest measure $\nu=\FUSF_G$ is obtained as the weak limit of the uniform spanning tree measures on finite induced subnetworks of $G$. The wired uniform spanning forest measure $\mu=\WUSF_G$ is obtained similarly, but with all vertices outside each finite subnetwork identified into a single vertex. Both $\mu$ and $\nu$ are probability measures on subsets of $E(G)$.

Pemantle \cite{Pemantle} proved that on $\mathbb Z^d$, $d\geq 2$, the two limits agree, although the limiting forest is connected precisely when $d\le4$. On a general network, Benjamini, Lyons, Peres and Schramm \cite[Theorem~7.3]{BLPS} proved that $\mu=\nu$ if and only if every harmonic function of finite Dirichlet energy is constant. They also showed that if the conductance-preserving automorphism group has an infinite vertex orbit, the two laws are mutually singular whenever they differ \cite[Corollary~8.2]{BLPS}. In that setting a single forest almost surely determines which boundary condition produced it. Does this remain true on every infinite network for which the two laws differ? This is Question~15.11 of \cite{BLPS} and Question~10.58 of \cite{LP}.

An example of Heicklen and Lyons \cite[Section~4]{HL} suggests that two distinct uniform spanning forest measures need not be mutually singular. They showed that, on certain transient trees, the conditional laws on the remaining edges, given that a fixed edge is present or absent, are not mutually singular.

In this paper, we give a negative answer to the question of \cite{BLPS}. Moreover, we can construct examples in which the two measures are distinct but mutually absolutely continuous and arbitrarily close in total variation.\smallskip

The examples are constructed as follows.

For each \(n\geq 0\), let
\begin{equation}\label{eq:parameters}
 C_n=2^{n^2},\qquad m_n=C_n^2,\qquad q_n=C_n/m_n.
\end{equation}
Let \(L_n\) be a set of \(m_n\) vertices, which we call the \emph{layer} of height \(n\). We construct a connected network \(H\), called a \emph{rail}, by connecting consecutive layers as follows: for each \(n\geq 0\), every vertex in \(L_n\) is connected to every vertex in \(L_{n+1}\) by an edge of conductance \(q_n/m_{n+1}\). Consequently, the total conductance from each vertex in \(L_n\) to \(L_{n+1}\) is \(q_n\), and the total conductance between the two layers is \(C_n\).

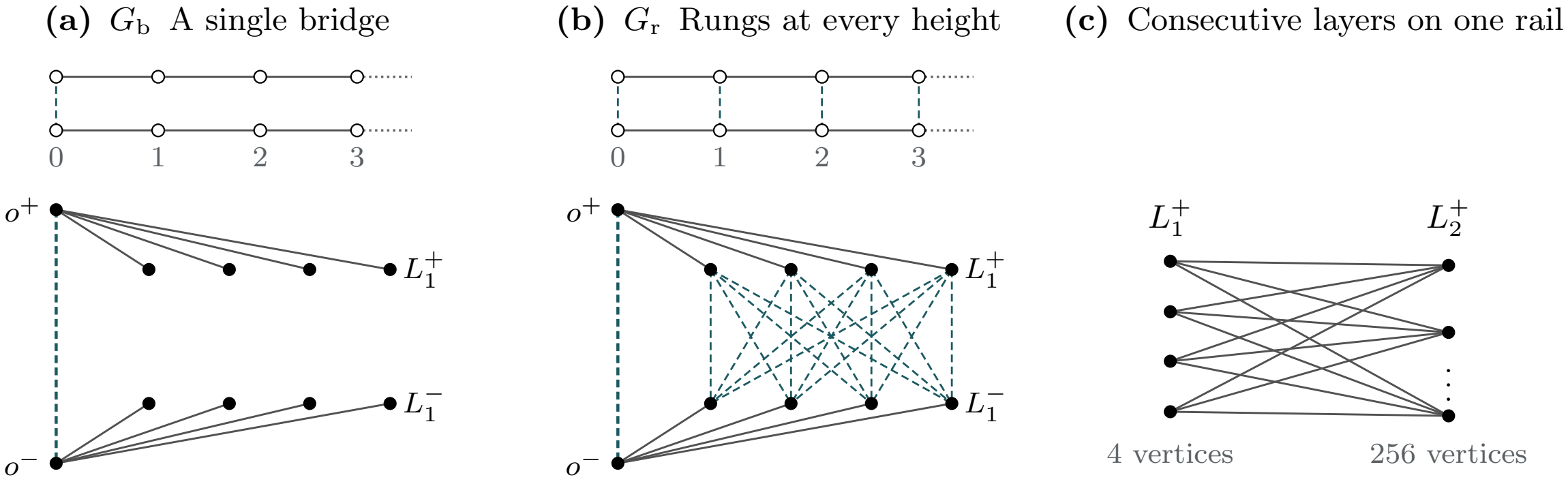
\begin{figure}[H]
\centering
\begin{tikzpicture}[x=1cm,y=1cm,font=\footnotesize,
  verticaljoin/.style={draw=black!68,line width=.55pt},
  crossjoin/.style={draw=railink,line width=.53pt,dash pattern=on 2.15pt off 1.2pt},
  vertex/.style={circle,fill=black,inner sep=0pt,minimum size=3.6pt},
  layer/.style={circle,draw=black,fill=white,inner sep=0pt,minimum size=3.4pt,line width=.42pt},
  grouplabel/.style={font=\scriptsize,inner sep=1pt}]
\foreach \offset/\rungmode in {0/0,5.45/1}{
  \begin{scope}[xshift=\offset cm]
    \foreach \yy in {2.00,2.52}{
      \draw[verticaljoin] (.10,\yy)--(3.02,\yy);
      \draw[black!60,densely dotted,line width=.65pt] (3.02,\yy)--(3.55,\yy);}
    \draw[crossjoin] (.10,2.00)--(.10,2.52);
    \ifnum\rungmode=1
      \foreach \xx in {1.09,2.08,3.02}{\draw[crossjoin] (\xx,2.00)--(\xx,2.52);}
    \fi
    \foreach \xx in {.10,1.09,2.08,3.02}{
      \foreach \yy in {2.00,2.52}{\node[layer] at (\xx,\yy) {};}}
    \foreach \xx/\idx in {.10/0,1.09/1,2.08/2,3.02/3}{
      \node[font=\scriptsize,text=railgray,below=1pt] at (\xx,2.00) {$\idx$};}
    \coordinate (p) at (.10,1.23);
    \coordinate (m) at (.10,-1.23);
    \foreach \i/\xx in {1/1.00,2/1.78,3/2.56,4/3.34}{
      \coordinate (p\i) at (\xx,.65);
      \coordinate (m\i) at (\xx,-.65);
      \draw[verticaljoin] (p)--(p\i);
      \draw[verticaljoin] (m)--(m\i);
    }
    \draw[crossjoin,line width=.85pt] (p)--(m);
    \ifnum\rungmode=1
      \foreach \i in {1,...,4}{\foreach \j in {1,...,4}{
        \draw[crossjoin] (p\i)--(m\j);
      }}
      \node at (1.66,3.05) {\textbf{(b)}\enspace $G_{\rm r}$\enspace Rungs at every height};
    \else
      \node at (1.66,3.05) {\textbf{(a)}\enspace $G_{\rm b}$\enspace A single bridge};
    \fi
    \foreach \pt in {p,m,p1,p2,p3,p4,m1,m2,m3,m4}{\node[vertex] at (\pt) {};}
    \node[grouplabel,anchor=east] at (.00,1.23) {$o^+$};
    \node[grouplabel,anchor=east] at (.00,-1.23) {$o^-$};
    \node[grouplabel,anchor=west] at (3.42,.65) {$L_1^+$};
    \node[grouplabel,anchor=west] at (3.42,-.65) {$L_1^-$};
  \end{scope}
}
\begin{scope}[xshift=10.68cm]
  \node at (1.62,3.05) {\textbf{(c)}\enspace Consecutive layers on one rail};
  \foreach \i/\yy in {1/.73,2/.24,3/-.24,4/-.73}{
    \coordinate (u\i) at (.23,\yy);
  }
  \foreach \j/\yy in {1/.69,2/.04,3/-.77}{
    \coordinate (v\j) at (2.93,\yy);
  }
  \foreach \i in {1,...,4}{\foreach \j in {1,...,3}{
    \draw[verticaljoin] (u\i)--(v\j);
  }}
  \foreach \pt in {u1,u2,u3,u4,v1,v2,v3}{\node[vertex] at (\pt) {};}
  \node[font=\scriptsize,inner sep=0pt] at (2.93,-.365) {$\vdots$};
  \node at (.23,1.15) {$L_1^+$};
  \node at (2.93,1.15) {$L_2^+$};
  \node[font=\scriptsize,text=railgray] at (.23,-1.13) {4 vertices};
  \node[font=\scriptsize,text=railgray] at (2.93,-1.13) {256 vertices};
\end{scope}
\end{tikzpicture}
\caption{In the diagrams, filled dots represent vertices, solid lines represent edges or collections of edges connecting consecutive layers within each rail, while dashed lines represent edges or collections of edges connecting two rails at the same height. In panels (a) and (b), open circles in the upper diagrams represent entire layers.}\label{fig:models}
\end{figure}

Next, we take two copies of \(H\), denoted by \(H^+\) and \(H^-\), and use them to construct two networks, \(G_{\mathrm{b}}\) and \(G_{\mathrm{r}}\). For each \(n\geq 0\), let \(L_n^+\) and \(L_n^-\) denote the corresponding layers in \(H^+\) and \(H^-\), respectively. We also regard the unique vertices \(o^+\in L_0^+\) and \(o^-\in L_0^-\) as the roots of \(H^+\) and \(H^-\), respectively.
The network \(G_{\mathrm{b}}\) is obtained by connecting the two roots \(o^+\) and \(o^-\) with a single edge of conductance \(1\) (which we refer to as the \emph{bridge}). To construct \(G_{\mathrm{r}}\), for each \(n\geq 0\), we connect every vertex in \(L_n^+\) to every vertex in \(L_n^-\) by an edge of conductance \((n+1)^{-2}m_n^{-2}\). We call the collection of edges connecting \(L_n^+\) and \(L_n^-\) the \emph{rung} at height \(n\), whose total conductance is \(B_n=(n+1)^{-2}\). See Figure \ref{fig:models} for an illustration.

On an infinite locally finite connected network $G$, we denote by $\BH(G)$ the space of bounded harmonic functions on $G$, including constants, and by $\HD(G)$ the space of harmonic functions on $G$ with finite Dirichlet energy.

For \(G=G_{\mathrm{b}}\) or \(G=G_{\mathrm{r}}\), every harmonic function is constant on each layer \(L_n^\pm\) and belongs to both \(\BH(G)\) and \(\HD(G)\). Using these properties, we can see that \(\dim(\HD(G))=2\). It then follows from \cite[Proposition 10.14]{LP} that the free and wired uniform spanning forest measures are distinct on both networks. However, the mutual singularity of $\mu$ and $\nu$ fails on these two networks.

\begin{theorem}\label{thm:main}
The connected locally finite networks $G_{\mathrm b}\subset G_{\mathrm r}$ defined above on the same vertex set have the following properties.
\begin{enumerate}[label=\textup{(\roman*)},leftmargin=*,nosep]
\item On $G_{\mathrm b}$, the forest laws satisfy $\nu\ll\mu$ but $\mu\not\ll\nu$.
\item On $G_{\mathrm{r}}$, the forest laws satisfy $\mu\ll \nu\ll\mu$ but $\nu\neq \mu$. 
\end{enumerate}
Moreover, for both $G=G_{\mathrm b}$ and $G=G_{\mathrm r}$, we have $\dim(\HD(G)/\mathbb R)=1$.
\end{theorem}

On $G_{\mathrm b}$, the bridge connecting $o^-,o^+$ is present $\nu$-almost surely, but has positive probability of being absent under $\mu$. Hence $\mu\not\ll\nu$. To prove $\nu\ll\mu$, we condition on the presence of the bridge and study the forest distributions on the two rails separately. Let $H$ be a single rail, and denote by $\pi$ the common law of its free and wired uniform spanning forests, and by $\widehat\pi$ the forest measure obtained by wiring its root vertex to infinity. We show
that $\pi\ll\widehat\pi$. To establish this, we express the Radon--Nikodym derivative of the marginal laws up to  layer $n$, $d\pi_n/d\widehat\pi_n$, in terms of an effective resistance. We then control this resistance using the number of vertices in the top layer connected to the root component, and obtain the required integrability from a random-walk intersection estimate.

On $G_{\mathrm r}$, there is no compulsory bridge, and the finite total rung conductance allows harmonic functions to have distinct limits along the two rails. At the same time,
the large number of potential crossing edges makes it likely that the wired forest contains a crossing at high layers with many descendants on both sides. To prove $\mu\ll\nu$,
we use such a crossing to show that the observed forest components carry a positive limiting conductance between the two rails. More precisely, we contract each component
in the observed forest and sum the effective conductances it contributes between the two rails. This sum is asymptotically proportional to the Radon--Nikodym derivative $d\nu/d\mu$. To prove the reverse absolute continuity, we use a coupling in which the two forests differ by a single edge.

Finally, in Section~\ref{sec:extensions}, we discuss generalizations of these counterexamples.
First, we start both rails at height $k$, set the total rung conductance at the new bottom to one, and take it to be $2^{-n}$ at each height $n>k$. The resulting laws have total variation distance at most $K2^{-k}$ for a constant $K$ independent of $k$. We also describe an extension to any prescribed finite or countably infinite harmonic Dirichlet dimension modulo constants.

We obtained these counterexamples in late September 2026. The second author announced them at the \href{https://ymsc.tsinghua.edu.cn/info/1053/4910.htm}{YMSC Probability Seminar} at Tsinghua University on November 5, 2026. We were recently informed that Shmalo \cite{Shmalo} obtained an independent negative answer. His preprint, posted on December~6, dates his constructions and proofs to December~2--3, 2026 \cite[p.~19]{Shmalo}. He proved strict absolute continuity of the free law with respect to the wired law on a simple graph of maximum degree three with unit conductances, and gave a one-ended example of the same type with distinct, nonsingular laws \cite[Theorems~1.2 and~1.3]{Shmalo}. Theorem~\ref{thm:main}(ii) answers his further question whether $\WUSF_G\ll\FUSF_G$ can hold when the laws differ.

\medskip

\noindent\textbf{Acknowledgements.} X.L.~thanks Yuval Peres for his encouragement during the talk at Tsinghua University. S.C. is supported by the General Research Fund grant (CUHK14304626) from the Research Grants Council of Hong Kong, and by a direct grant for research (4053774) from the Chinese University of Hong Kong. 
X.L. is supported by Beijing Natural Science Foundation (JQ26001), the National Key R\&D Program of China (No.~2021YFA1002700) and NSFC (No.~12631006). 

\medskip

\noindent\textbf{AI Usage Disclosure.} Discussions with commercial large language models helped the authors develop the main ideas, check the proofs and edit the exposition. The authors take full responsibility for the correctness of this work.

\section{Two rails joined by a bridge}\label{sec:bridge}
In this section we focus on $G_{\mathrm{b}}$ and prove Theorem \ref{thm:main} (i).
\begin{lemma}\label{lem:GbHD-dimension}
$\dim({\rm HD}(G_{\mathrm{b}}))=2$.
\end{lemma}
As a consequence, $\mu\neq\nu$  by \cite[Proposition 10.14]{LP}.
\begin{proof}
Since vertices on the same layer have identical transition probabilities, every harmonic function on $G_{\mathrm b}$ is
constant on each layer. Write $a_n$ and $b_n$ for its values
on $L_n^+$ and $L_n^-$, respectively. For any finite-energy
harmonic function $h$ and $m>n$, the Cauchy--Schwarz inequality
gives
\[
|a_m-a_n|^2\leq\left(\sum_{\ell=n}^{m-1}
C_\ell(a_{\ell+1}-a_\ell)^2\right)
\left(\sum_{\ell=n}^{m-1}C_\ell^{-1}\right)
\leq \mathcal E(h,h)\sum_{\ell\geq n}C_\ell^{-1},
\]
where $\mathcal{E}(h,h)$ is the Dirichlet energy of $h$ associated with the network $G_{\mathrm{b}}$. Since $\sum_{\ell\geq n}C_\ell^{-1}\to0$, the sequence $(a_n)$
converges to a finite limit. The same argument applies to $(b_n)$.
These two limits determine the function uniquely by the maximum
principle. Hence, $\dim\big(\HD(G_{\mathrm b})\big)\leq2$.

Conversely, let $(a_+,a_-)\in\mathbb R^2$ be any prescribed
pair of boundary values at infinity. For each $N$, let $h_N$ be the function that is harmonic on $\left(\bigcup_{n=0}^{N-1}L_n^+\right)\cup\left(\bigcup_{n=0}^{N-1}L_n^-\right)$ with boundary values
\[
h_N(x)=a_+\text{ for }x\in\bigcup_{n=N}^\infty L_n^+
\quad\hbox{ and }\quad
h_N(x)=a_-\text{ for }x\in\bigcup_{n=N}^\infty L_n^-.
\]
By the maximum principle, $h_N$ is bounded between $a_+$ and $a_-$. Moreover,
\[
\mathcal E(h_N,h_N)\leq\mathcal E(h_0,h_0)=(a_+-a_-)^2.
\]
Since the network is countable, by a diagonal argument, a subsequence $h_{N_m}$ converges pointwise to a function $h$. The local harmonicity equations and Fatou's lemma show that $h$ is harmonic on $G_{\mathrm{b}}$ and $\mathcal{E}(h,h)\leq (a_+-a_-)^2$. Moreover, by the Cauchy--Schwarz inequality and the uniform
energy bound, for $N_m>n$,
\[
|h_{N_m}(x)-a_\pm|^2
\leq(a_+-a_-)^2\sum_{\ell\geq n}C_\ell^{-1},\qquad x\in L_n^\pm.
\]
Letting $m\to\infty$ and then $n\to\infty$, we obtain $\lim_{n\to\infty}h|_{L_n^+}=a_+$ and
$\lim_{n\to\infty}h|_{L_n^-}=a_-$. Thus every prescribed pair of boundary values at infinity is realized by a bounded finite-energy harmonic function. Consequently, $\dim\big(\HD(G_{\mathrm b})\big)\geq2$.
\end{proof}

\begin{proof}[Proof of Theorem \ref{thm:main} (i)]
    It remains to prove $\nu\ll\mu$ and $\mu\not\ll\nu$.
    Let $H$ be a rail, with $o$ being its root. $H$ is a transient network with
\begin{equation}\label{eq:bridge-rho}
 \rho=R_H(o,\infty)=\sum_{n\ge0}C_n^{-1}<\infty.
\end{equation}
On a single rail the harmonicity equations force the values on all layers to equal the value at the root. The free and wired uniform spanning forests on \(H\) therefore have a common law \(\pi\) by \cite[Proposition 10.14]{LP}. We also denote by \(\widehat\pi\) the forest measure with $o$ wired with $\infty$. In other words, $\widehat\pi$ is the weak limit of the uniform spanning tree measures on finite subnetworks of \(H\), with the root \(o\) and all vertices outside each finite subnetwork identified into a single vertex. The bridge $e$ is present $\nu$-almost surely, whereas
\[
\mu(e\in F)=i^e_W(e)=\frac{2\rho}{1+2\rho},
\]
where $i^e_W$ is the unit wired current between the endpoints of $e$. See \cite[Section 9.1 and (10.3)]{LP}.
Under the wired law $\mu$, the presence of $e$ changes the boundary condition on one of the two
rails. More precisely, listing the bridge indicator first, we have
\begin{align}
\nu&=\delta_1\otimes\pi\otimes\pi,\label{e:nulaw}\\
 \mu&=\frac{1}{1+2\rho}\,\delta_0\otimes\pi\otimes\pi
      +\frac{\rho}{1+2\rho}\,\delta_1\otimes
           (\pi\otimes\widehat\pi+\widehat\pi\otimes\pi).\label{e:mulaw}
\end{align}
Indeed, in a wired truncation let $Z_N$ be the tree partition function of one rail and $Y_N$ the partition function of two-component forests separating its root from the sink. If $e$ is absent, the total weight is $Z_N^2$. If $e$ is present, exactly one rail separates its root from the sink, giving weight $Z_NY_N$ for each choice of rail. In each case the weights factor. By \eqref{e:partition}, $Y_N/Z_N$ is the root-to-sink resistance, which tends to $\rho$. This gives \eqref{e:mulaw}.

Thus $\mu\not\ll\nu$. To obtain $\nu\ll\mu$ from \eqref{e:nulaw} and \eqref{e:mulaw}, it remains to show
\begin{equation}\label{eq:pillhatpi}
 \pi\ll\widehat\pi,
\end{equation}
which we will prove in Lemma \ref{lem:bridge-rooted} below.
\end{proof}
The rest of this section is dedicated to the proof of Lemma \ref{lem:bridge-rooted}.

\subsection{A bound on the number of vertices reached at height \texorpdfstring{$n$}{n}}
We first give a bound on the number of vertices reached by a wired component, and then apply it to compare the two laws. We use the estimate on the single rail $H$ and on the network $G_{\mathrm r}$. For each $n\geq 0$, let $H_n$ denote the set of vertices at  height $n$ in the network under consideration; that is,
$H_n=L_n$ for $H$ and
$H_n=L_n^+\cup L_n^-$ for $G_{\mathrm r}$.
For each vertex $v$, let
$
d(v)=\sum_{w\sim v}c(v,w)
$
denote the weighted degree of $v$, where $c(v,w)$ is the
conductance of the edge joining $v$ and $w$.
For a vertex $o$, denote by $T_W(o)$
the component containing $o$ in the wired uniform spanning forest.

\begin{lemma}\label{lem:population}
Suppose that $\sum_{n\geq 0}q_n<\infty$ and that there exist
constants $K,M\geq 1$ such that
\[
 K^{-1}q_n\leq d(v)\leq Kq_n
 \quad\text{for all }v\in H_n,\ n\geq 0.
\]
Suppose further that the expected number of visits of the
network random walk to any given height is bounded by $M$,
uniformly in the starting vertex and the height. Then for each $o$,
\[
 \sup_{n\geq 0}\mathbb E_\mu
 \big[q_n|T_W(o)\cap H_n|\big]
 \leq K^2M^2\sum_{j\geq 0}q_j<\infty.
\]
These hypotheses hold on a single rail and on $G_{\mathrm r}$.
\end{lemma}

\begin{proof}
Write $G(x,z)$ for the expected number of visits to $z$ by the random walk starting from $x$. Running Wilson's algorithm rooted at infinity first from $o$ and then from $v$ \cite{BLPS,Wilson}, we see that $o\leftrightarrow v$ if and only if
the second walk hits the loop-erasure of the first.
By counting the intersections of two independent random
walks, we obtain
\[
 \mu(o\leftrightarrow v)
 \leq \sum_z G(o,z)G(v,z).
\]
By the reversibility of the random walk and the assumptions
of the lemma, uniformly in $n$ and $z$,
\[
\begin{aligned}
q_n\sum_{v\in H_n}G(v,z)
=d(z)\sum_{v\in H_n}
       \frac{q_n}{d(v)}G(z,v)\leq Kd(z)\sum_{v\in H_n}G(z,v)\leq KMd(z).
\end{aligned}
\]
Consequently,
\[
\begin{aligned}
&\mathbb E_\mu\big[q_n|T_W(o)\cap H_n|\big]
=q_n\sum_{v\in H_n}\mu(o\leftrightarrow v)
\leq \sum_z G(o,z)q_n
       \sum_{v\in H_n}G(v,z)\\
\leq\;& KM\sum_z G(o,z)d(z)\leq K^2M\sum_{j\geq 0}q_j
       \sum_{z\in H_j}G(o,z)
\leq K^2M^2\sum_{j\geq 0}q_j<\infty.
\end{aligned}
\]
This proves the desired uniform bound.

It remains to verify the hypotheses for a single rail and
for $G_{\mathrm r}$. On either network, the weighted degree
at height $n$ lies between $q_n$ and $3q_n$. Hence the
degree assumption holds with $K=3$.

At every visit to height $j\geq 0$, the probability of moving
to height $j+1$ in the next step is at least
\[
\frac{C_j}{C_{j-1}+C_j+1}\quad\hbox{ with }C_{-1}=0.
\]
Therefore, at every visit to a height, there is probability
at least
\[
p=\prod_{j\geq 0}
\frac{C_j}{C_{j-1}+C_j+1}>0,
\qquad C_{-1}=0,
\]
of moving strictly up forever. By the strong Markov property, the expected number of
visits to any given height is bounded by $1/p$, uniformly
in the starting vertex and the height. Thus the visit
assumption holds with $M=1/p$.
\end{proof}

\subsection{Wiring the bottom vertex to infinity}
We first recall a finite-network identity. Let $\Gamma$ be a finite connected network with two distinct vertices $o,s$. Write $Z(\Gamma)$ for the spanning tree partition function and $Y(\Gamma)$ for the partition function of spanning two-component forests separating $o$ and $s$. Here, the partition function is the sum of the weights $w(F)=\prod_{e\in F}c(e)$
over the corresponding spanning trees or forests $F$.
By the matrix tree theorem (see \cite[Exercise 4.30]{LP}),
\begin{equation}\label{e:partition}
\frac{Y(\Gamma)}{Z(\Gamma)}
=R_{\mathrm{eff}}^\Gamma(o,s).
\end{equation}
We are now ready to prove \eqref{eq:pillhatpi}.
\begin{lemma}\label{lem:bridge-rooted}
$\pi\ll\widehat\pi$ with a square-integrable density.
\end{lemma}
\begin{proof}
Let $V_n=\bigcup_{j=0}^n L_j$, and let $\pi_n,\widehat\pi_n$ be the marginal laws on the edges with both endpoints in $V_n$.
Fix $N>n$, and let $\Gamma^{(N)}$ be the finite network obtained by wiring the complement of $V_N$ to a vertex $s$. Let $\pi^{(N)}$ be the uniform spanning tree on $\Gamma^{(N)}$ and $\widehat\pi^{(N)}$ the uniform spanning two-component forest law separating $o$ and $s$ on $\Gamma^{(N)}$. Write $\pi_n^{(N)},\widehat\pi_n^{(N)}$ for the corresponding marginals.

For a forest configuration $f$ on edges with both endpoints in $V_n$, let $t_n=t_n(f)$ be the number of vertices in $L_n$ connected to $o$ in $f$. By contracting the present edges and deleting the absent edges in $\Gamma^{(N)}$, we obtain a network $\Gamma^{(N)}(f)$. Let $o_f$ denote the vertex corresponding to the component containing $o$.
For each forest configuration $f$ with $\pi^{(N)}_n(f)>0$, since the observed edges
contribute the same factor to both partition functions, \eqref{e:partition} implies
\[
\frac{\pi_n^{(N)}(f)}{\widehat\pi_n^{(N)}(f)}
=\frac{R_{\mathrm{eff}}^{\Gamma^{(N)}}(o,s)}{R_{\mathrm{eff}}^{\Gamma^{(N)}(f)}(o_f,s)}.
\]
By symmetry, each exterior layer is equipotential. Every contracted component other than the root component is attached only to $L_{n+1}$ and carries no current.
The root component has total conductance $q_nt_n(f)$
to $L_{n+1}$. Hence, by series reduction,
\[
R_{\mathrm{eff}}^{\Gamma^{(N)}(f)}(o_f,s)
=(q_nt_n(f))^{-1}
+\sum_{k=n+1}^{N}C_k^{-1}.
\]
For every $f$ with $\pi_n(f)>0$, letting $N\to\infty$
and using
$R_{\mathrm{eff}}^{\Gamma^{(N)}}(o,s)\to\rho$ and
the convergence of the finite-volume marginals, we obtain
\begin{equation}\label{eq:bridge-likelihood}
D_n(f):=\frac{d\pi_n}{d\widehat\pi_n}(f)
=\frac{\rho}
{(q_nt_n(f))^{-1}+\sum_{k>n}C_k^{-1}}.
\end{equation}
In particular, $\pi_n\ll\widehat\pi_n$.

Finally, the component of $o$ in the observed forest
is contained in its component in the full wired forest
on $H$. By Lemma~\ref{lem:population},
\[
\sup_n\mathbb E_\pi[q_nt_n]<\infty.
\]
Consequently,
\[
\mathbb E_{\widehat\pi}[D_n^2]
=\mathbb E_\pi[D_n]
\leq \rho\,\mathbb E_\pi[q_nt_n].
\]
Thus $(D_n)_{n\geq0}$ is an $L^2$-bounded martingale
under $\widehat\pi$. Its $L^2$ limit is the
Radon--Nikodym derivative $d\pi/d\widehat\pi$.
\end{proof}

\section{Rungs at every height}\label{sec:rungs}
In this section we focus on $G_{\mathrm r}$ and prove Theorem \ref{thm:main} (ii).
We now modify the bridge network $G_{\mathrm b}$ by adding rungs between the two rails at every positive height $n$, with total conductance $B_n=(n+1)^{-2}$. The resulting network is $G_{\mathrm r}$ as in Section \ref{sec:introduction}. Since the two rails
are connected by a rung at every height, the vertices above any finite set form a connected subnetwork. Consequently, $G_{\mathrm r}$ has one end.

The proof of Lemma~\ref{lem:GbHD-dimension} applies with the trial energy $\mathcal E(h_0,h_0)=(a_+-a_-)^2\sum_{n\ge0}B_n<\infty$.
\begin{lemma}\label{lem:GrHD-dimension}
$\dim({\rm HD}(G_{\mathrm{r}}))=2$. As a consequence $\mu\neq\nu$.
\end{lemma}
On either network, the harmonicity equations determine the values on successive layers from the two bottom values. Thus all harmonic functions lie in the two-dimensional space $\HD$. It remains to show $\mu\ll\nu\ll\mu$.

\subsection{Proof of \texorpdfstring{$\nu\ll\mu$}{absolute continuity of the free law}}
In this subsection, we prove $\nu\ll\mu$. The following general observation on martingales will be used.

\begin{lemma}\label{lem:likelihood}
Let $\alpha$ and $\beta$ be probability measures on a measurable space $(\Omega,\mathcal F)$. Let $(\mathcal F_n)_{n\geq0}$ be a filtration such that
$\sigma(\bigcup_{n\geq0}\mathcal F_n)=\mathcal F$. For each $n\geq0$, let $\alpha_n$ and $\beta_n$ denote the restrictions of $\alpha$ and $\beta$ to $(\Omega,\mathcal F_n)$, respectively. Assume that $\alpha_n$ and $\beta_n$ are equivalent for every $n\geq0$, and set $D_n=d\beta_n/d\alpha_n$. Then $(D_n)$ converges $\alpha$-almost surely to a finite limit $D_\infty$. Moreover, $\alpha$ is absolutely continuous with respect to $\beta$ if and only if $D_\infty$ is strictly positive
$\alpha$-almost surely.
\end{lemma}
\begin{proof}
The nonnegative $\alpha$-martingale $(D_n)$ converges $\alpha$-almost surely to a finite limit $D_\infty$.
Applying \cite[Theorem~4.3.5]{Durrett} to $D_n^{-1}=d\alpha_n/d\beta_n$, we find that the singular part of $\alpha$ with respect to $\beta$ has total mass $\alpha(\limsup_n D_n^{-1}=\infty)=\alpha(D_\infty=0)$, which proves the claim.
\end{proof}

Let $\mathcal F_n$ be the $\sigma$-field generated by the edges
with both endpoints in $V_n=\bigcup_{j\leq n}H_j$, and let
$\mu_n,\nu_n$ be the marginal laws of $\mu,\nu$ on $\mathcal F_n$.
The local equivalence $\nu_n\sim\mu_n$ is proved in Lemma~\ref{lem:rung-stat} below. On their common support write
\[
D_n(f):=\frac{d\nu_n}{d\mu_n}(f)
\]
and
\[
D_n^{-1}(f):=\frac{d\mu_n}{d\nu_n}(f).
\]
To prove $\nu\ll\mu$, we will show that
$\lim_{n\to\infty}D_n^{-1}>0\ \nu\text{-a.s.}$

\smallskip

We first establish some estimates for $D_n$. Let
$H_n=L_n^+\cup L_n^-$. For each component $T$ of a forest
configuration $f$ on the edges with both endpoints in $V_n$,
write $t_T^\pm=|T\cap L_n^\pm|$ and define
\begin{equation}\label{eq:rung-stat}
A_n(f)=q_n\sum_T\frac{t_T^+t_T^-}{t_T^++t_T^-},
\end{equation}
where the sum is over all components of $f$ that intersect
$H_n$. Indeed, if $T$ intersects $L_n^+$ and $L_n^-$ in
$a$ and $b$ vertices, respectively, then
$q_n ab/(a+b)$ is the effective conductance between
$L_{n+1}^+$ and $L_{n+1}^-$ through $T$.
Write $r_i=\sum_{j\geq i}C_j^{-1}$.

\begin{lemma}\label{lem:rung-stat}
The measures $\mu_n$ and $\nu_n$ are equivalent for each $n$. There exists $R_*>0$ such that
\begin{equation}\label{eq:rung-squeeze}
  \frac{R_* A_n}{1+2r_{n+1}A_n}
  \leq D_n
  \leq R_*\left(A_n+\sum_{j>n}B_j\right).
\end{equation}
Consequently, $A_n\to A_\infty=D_\infty/R_*<\infty$
$\mu$-a.s., where $D_\infty$ is the
$\mu$-a.s. limit of $D_n$.
\end{lemma}
\begin{proof}
Fix $M>n$. Let $\Gamma^{(M)}$ be the finite network obtained by identifying all vertices on the positive rail at heights greater than $M$
into a single vertex $a$, and all vertices on the negative rail at heights greater than $M$ into a single vertex $b$, discarding loops and combining the parallel edges between $a$ and $b$. Let $\nu^{(M)}$ be the uniform spanning tree on $\Gamma^{(M)}$, and
let $\mu^{(M)}$ be the uniform spanning tree after identifying $a$ and $b$. Write
$\nu_n^{(M)}$ and $\mu_n^{(M)}$ for their marginal laws on $\mathcal F_n$. The wired marginal tends to $\mu_n$ by definition. To see that the free marginal tends to $\nu_n$, start with the free truncation on $V_{M+1}$. A unit current driven across any edge in $V_n$ has constant voltage on each of $L_{M+1}^+$ and $L_{M+1}^-$ by symmetry. Shorting each of these layers separately therefore preserves the transfer currents on $V_n$, hence the tree marginal there by the transfer-current theorem \cite[Section~4.2]{LP}. To obtain $\Gamma^{(M)}$ one need only add an $a$--$b$ edge of conductance $t_M=\sum_{j>M+1}B_j$. Its inclusion probability is at most $t_M(2r_0+B_0^{-1})$, by routing a unit flow down the two rails and across the bottom rung. Conditional on its absence the previous tree law is recovered, so the change in the marginal tends to zero.

The two finite tree laws have the same support on $V_n$, consisting of forests $f$ whose components all meet $H_n$. Indeed, the exterior is connected, and $f$ contains no path between $a$ and $b$. Contract its present edges and delete its absent edges to obtain $\Gamma^{(M)}(f)$. By \eqref{e:partition},
\begin{equation}\label{e:ratioM}
\frac{\nu_n^{(M)}(f)}{\mu_n^{(M)}(f)}
=\frac{R_{\mathrm{eff}}^{\Gamma^{(M)}}(a,b)}
{R_{\mathrm{eff}}^{\Gamma^{(M)}(f)}(a,b)}.
\end{equation}
Separately shorting the two rail tails in the network for $M+1$ recovers the network for $M$, also after conditioning on $f$. Both resistances thus increase with $M$. The numerator is at most $2r_0+B_0^{-1}$, and the denominator is at most $2r_{n+1}+B_{n+1}^{-1}$ by using the rung at height $n+1$. Both are positive already at $M=n+1$. Their limits $R_*$ and $R_n(f)$ therefore lie in $(0,\infty)$. Passing to the limit in \eqref{e:ratioM} after cross-multiplying gives $\nu_n(f)R_n(f)=\mu_n(f)R_*$, proving local equivalence. On the common support,
\begin{equation}\label{e:sec3ratio}
D_n(f)=\frac{d\nu_n}{d\mu_n}(f)
=\frac{R_*}{R_n(f)}.
\end{equation}
In $\Gamma^{(M)}(f)$ the voltage for a current between $a$ and $b$ is constant on each layer above height $n$. After shorting each such layer, a component $T$ of $f$ is attached to the two vertices at height $n+1$ with conductances
$q_nt_T^+$ and $q_nt_T^-$, respectively. By series reduction,
the effective conductance contributed by $T$ is
$q_n\frac{t_T^+t_T^-}{t_T^++t_T^-}$. Summing over all observed
components, the resulting conductance is $A_n(f)$. By shorting the two rails or deleting all rungs above height $n$, we obtain
\[
\frac{1}{A_n(f)+\sum_{j>n}B_j}
\leq R_n(f)
\leq \frac{1}{A_n(f)}+2r_{n+1}.
\]
These resistance bounds, together with \eqref{e:sec3ratio}, imply \eqref{eq:rung-squeeze}. Since $D_n$ has a finite $\mu$-almost sure limit and $r_{n+1}\to0$, the lower bound first gives $A_n\le D_n/(R_*-2r_{n+1}D_n)$ for all large $n$. The upper bound then yields $A_n\to D_\infty/R_*$ as claimed.
\end{proof}

\begin{lemma}
On $G_{\mathrm{r}}$, $\nu\ll\mu$.
\end{lemma}
\begin{proof}
We have already shown that $\dim({\rm HD}(G_{\mathrm r})/\mathbb R)=1$
at the beginning of the section. By
\cite[Proposition~10.3]{LyonsDPP}, there exist a probability space
$(\Omega,\mathcal F,\mathbb P)$ and two random spanning forests
$W$ and $F$ on this space such that
\begin{equation}\label{eq:rung-coupling}
\mathcal L_{\mathbb P}(W)=\mu,\qquad
\mathcal L_{\mathbb P}(F)=\nu,\qquad
F=W\cup\{e\}\quad \mathbb P\text{-a.s.},
\end{equation}
where $e$ is a random edge joining two distinct components of $W$.
Let $v$ be an endpoint of $e$. For all sufficiently large $n$,
the edge $e$ joins two distinct components $T_1,T_2$ of the
restriction of $W$ to $V_n$, with $v\in T_2$.
Writing $t_i^\pm=|T_i\cap L_n^\pm|$, we have
\[
\begin{aligned}
A_n(F)-A_n(W)
&=q_n\bigg[
\frac{(t_1^++t_2^+)(t_1^-+t_2^-)}
{t_1^++t_2^++t_1^-+t_2^-}
-\frac{t_1^+t_1^-}{t_1^++t_1^-}
-\frac{t_2^+t_2^-}{t_2^++t_2^-}
\bigg]\\
&\le q_n(t_2^++t_2^-)
\le q_n|T_W(v)\cap H_n|,
\end{aligned}
\]
where $T_W(v)$ denotes the component of $v$ in $W$.

By Lemma~\ref{lem:population} and Fatou's lemma, for each fixed
vertex $x$,
\[
\liminf_{n\to\infty}q_n|T_W(x)\cap H_n|<\infty
\quad \mathbb P\text{-a.s.}
\]
Since the network is countable, this holds simultaneously for
all vertices $x$, and hence for the random vertex $v$ chosen above.
Moreover, $A_n(W)$ converges to a finite limit
$\mathbb P$-almost surely by Lemma~\ref{lem:rung-stat}.
Thus,
\[
\liminf_{n\to\infty}A_n(F)<\infty
\quad \mathbb P\text{-a.s.}
\]
By \eqref{eq:rung-squeeze}, this implies
\[
\liminf_{n\to\infty}D_n(F)<\infty
\quad \mathbb P\text{-a.s.}
\]
Since $F\sim\nu$, we obtain $\limsup_{n\to\infty}D_n(F)^{-1}>0$ $\mathbb P$-a.s. By Lemma~\ref{lem:likelihood}, $D_n^{-1}$ converges $\nu$-a.s., so its limit is strictly positive and hence $\nu\ll\mu$.
\end{proof}

\subsection{A crossing with descendants on both rails}
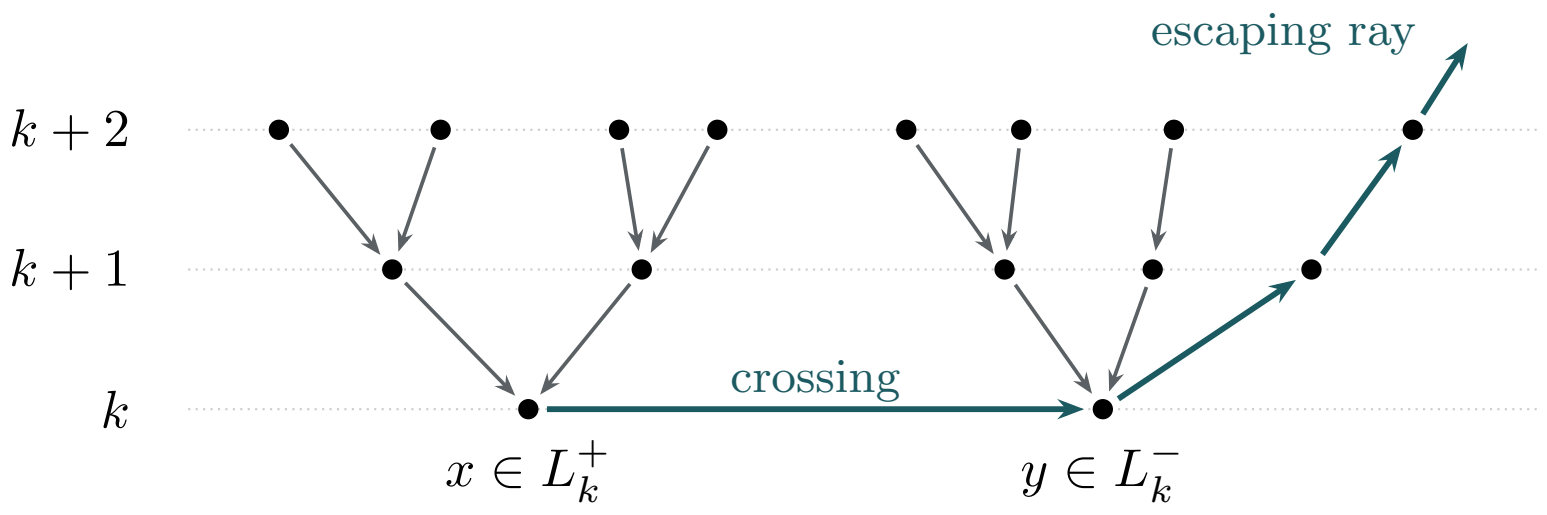
\begin{figure}[htb]
\centering
\begin{tikzpicture}[x=1cm,y=.88cm,font=\small,>=Stealth,
 tree/.style={-{Stealth[length=4pt]},shorten >=1.4pt,shorten <=1.4pt,line width=.7pt,railgray},
 ray/.style={-{Stealth[length=5pt]},shorten >=1.4pt,shorten <=1.4pt,line width=1.1pt,railink},
 dot/.style={circle,fill=black,inner sep=1.35pt}]
 \node[anchor=east] at (-.6,0) {$k$};
 \node[anchor=east] at (-.6,1.05) {$k+1$};
 \node[anchor=east] at (-.6,2.1) {$k+2$};
 \foreach \z in {0,1.05,2.1}{\draw[black!20,densely dotted] (-.35,\z)--(8.6,\z);}
 \foreach \p/\x/\y in {x/1.9/0,y/5.7/0,a/1.0/1.05,b/2.65/1.05,c/5.05/1.05,d/6.03/1.05,p/.25/2.1,q/1.32/2.1,r/2.5/2.1,s/3.15/2.1,t/4.4/2.1,u/5.16/2.1,v/6.17/2.1,w/7.08/1.05,j/7.75/2.1}{\node[dot] (\p) at (\x,\y) {};}
 \foreach \i/\j in {p/a,q/a,r/b,s/b,a/x,b/x,t/c,u/c,v/d,c/y,d/y}{\draw[tree] (\i)--(\j);}
 \draw[ray] (x)--node[above,fill=white,inner sep=1pt,text=railink,font=\footnotesize]{crossing} (y);
 \draw[ray] (y)--(w);\draw[ray] (w)--(j);\draw[ray] (j)--(8.14,2.8);
 \node[below=2pt] at (x) {$x\in L_k^+$}; \node[below=2pt] at (y) {$y\in L_k^-$};
\node[anchor=east,text=railink,font=\footnotesize] at (7.91,2.82) {escaping ray};
\end{tikzpicture}
\caption{First arrows point towards $x$ or $y$ along the grey branches. From $x$ the path crosses to $y$ and then rises forever on the minus rail. Every displayed arrow survives in Wilson's forest. At each later height the two descendant families belong to a single component already within the observed levels.}\label{fig:crossing}
\end{figure}

To finish the proof of Theorem~\ref{thm:main}(ii), we prove $\mu\ll\nu$. By Lemmas~\ref{lem:rung-stat} and~\ref{lem:likelihood}, it suffices to show $A_\infty>0$ $\mu$-a.s. By \eqref{eq:rung-stat}, it is enough to find a crossing of the wired forest whose component $T_n$ in the restriction to $V_n$ satisfies
\begin{equation}\label{e:tree}
\liminf_{n\to\infty}q_n|T_n\cap L_n^+|>0\quad\hbox{and}\quad
\liminf_{n\to\infty}q_n|T_n\cap L_n^-|>0.
\end{equation}
Figure~\ref{fig:crossing} shows the part of the forest used in the proof.

We use the cycle-popping representation of Wilson's algorithm rooted at infinity. At each vertex, place an infinite stack of independent outgoing arrows sampled according to the random-walk transition probabilities, with the stacks at distinct vertices independent. Write $S_n=C_{n-1}+C_n+B_n$, with $C_{-1}=0$. At a vertex of height $n$, the first arrow points up, down, or across with probabilities $C_n/S_n$, $C_{n-1}/S_n$, and $B_n/S_n$, respectively. Whenever the current top arrows form a directed cycle, pop that cycle by removing the top arrow at each of its vertices and exposing the next arrow in each stack. Repeat this operation so that every directed cycle that appears is eventually popped. Since the network is transient, each vertex is popped only finitely many times almost surely. The limiting top arrows, with orientations forgotten, form a forest with law $\mu$; see \cite[Section 4.1 and Proposition 10.1]{LP}.

\begin{lemma}\label{lem:descendants}
Fix a vertex $z$ at height $k$. For $n\ge k$, let $Z_n(z)$ count the vertices at height $n$ on the same rail whose first-arrow paths reach $z$ in $n-k$ downward steps. With $C_n,m_n,q_n$ as in \eqref{eq:parameters} and $0\le B_j\le1$ for $j>k$, the limit $U_z=\lim_{n\to\infty}q_n Z_n(z)$ exists almost surely and in $L^2$. Put $a_k=\prod_{j>k} C_j/S_j$. Then
\begin{equation}\label{eq:rung-survive}
\mathbb P(U_z=0)\le\delta_k:=\frac{\sum_{j>k}q_j}{a_kq_k}=O(4^{-k}),
\qquad
\mathbb E|U_z-q_k|=O(q_k2^{-k}).
\end{equation}
The bounds are uniform in $z$ and the indicated rung conductances.
\end{lemma}

\begin{proof}
We have $Z_k(z)=1$ and, conditionally on $Z_n(z)$,
\[
Z_{n+1}(z)\sim\operatorname{Bin}\left(
m_{n+1},\frac{C_nZ_n(z)}{S_{n+1}m_n}
\right).
\]
Set $a_{k,k}=1$ and $a_{k,n}=\prod_{j=k+1}^{n}C_j/S_j$ for $n>k$, and recall that $q_n=C_n/m_n$. Then $M_n=q_nZ_n(z)/a_{k,n}$ is a martingale with mean $q_k$. The binomial variance bound gives
\[
\mathbb E[(M_{n+1}-M_n)^2\mid\mathcal G_n]
\le \frac{q_{n+1}}{a_{k,n+1}}M_n\quad\hbox{ with }\mathcal G_n=\sigma(Z_k(z),\ldots,Z_n(z)).
\]
Since $a_{k,n}\ge a_k>0$ and $\sum_nq_n<\infty$, $M_n$ converges in $L^2$ and almost surely to a limit $M_\infty$. By orthogonality of martingale increments,
\begin{equation}\label{e:variance}
\mathbb E[(M_\infty-q_k)^2]
=\sum_{n=k}^{\infty}
\mathbb E[(M_{n+1}-M_n)^2]
\le \frac{q_k}{a_k}\sum_{j>k}q_j.
\end{equation}
Thus $q_nZ_n(z)\to U_z=a_kM_\infty$ almost surely and in $L^2$. Chebyshev's inequality and \eqref{e:variance} give $\mathbb P(U_z=0)=\mathbb P(M_\infty=0)\le\delta_k$. The same variance bound gives
\[
\mathbb E|U_z-q_k|
\le (1-a_k)q_k+\left(a_kq_k\sum_{j>k}q_j\right)^{1/2}.
\]
Since $C_n=2^{n^2}$ and $q_n=C_n^{-1}$, we have
$1-a_k\le\sum_{j>k}(C_{j-1}+1)/C_j=O(4^{-k})$ and
$\sum_{j>k}q_j/q_k=O(4^{-k})$. This proves \eqref{eq:rung-survive}.
\end{proof}

\begin{proof}[Proof of Theorem~\ref{thm:main}(ii)]
Now fix a height $k\ge0$. The number of first arrows from $L_k^+$ to $L_k^-$ has distribution $\operatorname{Bin}(m_k,B_k/S_k)$. Thus
\begin{equation}\label{e:pcrossing}
\mathbb P(\text{at least one first arrow from }L_k^+
\text{ to }L_k^-)
\ge 1-\exp\left(-\frac{m_kB_k}{S_k}\right).
\end{equation}
On this event, choose the first such arrow in a fixed ordering and write it as $x\to y$. The choice uses only plus-side arrows at height $k$ and is independent of the arrows above $k$ that determine the descendant counts. Hence Lemma~\ref{lem:descendants} gives conditional probability at most $\delta_k$ for each of $U_x=0$ and $U_y=0$. Moreover, the first-arrow path from $y$ goes strictly upwards forever with probability
\begin{equation}\label{e:toinfinity}
\mathbb P(\text{the first-arrow path from }y
\text{ goes strictly upwards forever})
=\prod_{j\ge k}\frac{C_j}{S_j}
\longrightarrow1.
\end{equation}
Combining these estimates with a union bound, we see that, with probability at least
\[
1-\exp\left(-\frac{m_kB_k}{S_k}\right)
-2\delta_k-\left(1-\prod_{j\ge k}\frac{C_j}{S_j}\right),
\]
there is a crossing $x\to y$, the first-arrow path from $y$ goes strictly upwards forever, and both $U_x$ and $U_y$ are positive.

On this event, every downward first-arrow path counted by $Z_n(x)$ reaches $x$, crosses to $y$, and follows the upward ray. Every path counted by $Z_n(y)$ reaches $y$ and follows the same ray. A downward path to $y$ cannot meet the rising ray above height $k$, since its first arrow at a common vertex would have to point both up and down. Thus all these forward orbits are infinite and simple, and none of their arrows can be the first one popped. The two descendant families are therefore joined through $x\to y$ inside $V_n$, so the component $T_n$ of this crossing satisfies
\[
q_n|T_n\cap L_n^+|\ge q_nZ_n(x)\longrightarrow U_x>0,\qquad
q_n|T_n\cap L_n^-|\ge q_nZ_n(y)\longrightarrow U_y>0.
\]
The probability bound tends to one as $k\to\infty$. Thus almost surely some crossing satisfies \eqref{e:tree}, and $A_\infty>0$.
Lemmas~\ref{lem:likelihood} and~\ref{lem:rung-stat} now imply
$\mu\ll\nu$.
\end{proof}

\begin{corollary}\label{cor:three-ends}
Let $G$ be an infinite connected locally finite network whose free and wired forest laws are distinct and not mutually singular. Under either law the forest almost surely has infinitely many components and infinitely many excessive ends. Moreover, for every vertex $o$ and every integer $m\ge1$, the tree containing $o$ has at least $m$ ends with positive probability.
\end{corollary}
\begin{proof}
Write $K$ for the number of trees and $\xi=\sum_T(\operatorname{ends}(T)-1)$ for the total number of excessive ends, counting an infinite summand as $\infty$. Both are almost surely constant under each law \cite[Corollaries~3.2 and~3.3]{LiYu}. Nonsingularity forces the constants to agree. Couple the wired and free forests so that $W\subseteq F$ \cite[Section~5]{BLPS}. Since their laws differ, $F\setminus W$ is nonempty with positive probability. Adding one such edge joins two infinite trees. It lowers $K$ by one if $K$ is finite and raises $\xi$ by one if $\xi$ is finite. Further inclusion in a forest can only decrease $K$ and increase $\xi$, since disjoint rays representing distinct ends of the joined trees still represent distinct ends in the larger tree. Thus both common constants are infinite.

Since the laws differ, $G$ is transient. Orient $W$ towards infinity, so each tree has one end selected by its orientation. Since $\xi=\infty$, we can choose $m$ disjoint rays directed from infinity towards their initial vertices, representing distinct ends other than the selected ends. Take a finite connected vertex set $S$ containing $o$ and the initial vertices of all these rays. Some forward path has a last exit $b\to z$ from $S$. By countability we can fix $S,b,z$ for which these events occur with positive probability. Direct a spanning tree of $S$ towards $b$. In order of increasing tree distance from $b$, update the outgoing arrow of each vertex other than $b$ to point to its parent. The parent's forward path already leads through $b\to z$ and stays outside $S$ thereafter, so the update changes only the child's outgoing arrow. The disjoint tails of all $m$ rays now feed into the tree of $o$. By update tolerance \cite[Corollary~3.5]{Hutchcroft}, this occurs with positive wired probability. The coupling $W\subseteq F$ gives the same conclusion under the free law.
\end{proof}

\begin{remark}
On $G_{\mathrm r}$ every tree almost surely has infinitely many ends under either law. To see this, fix a vertex $z$. Conditional on the first arrows through height $n$, each of its $Z_n(z)$ descendants $v$ at that height has probability at most $\delta_n$ of satisfying $U_v=0$, by Lemma~\ref{lem:descendants}. The conditional probability that more than half have $U_v=0$ is therefore at most $2\delta_n$. Since $\sum_n\delta_n<\infty$, on $\{U_z>0\}$ at least half of the $Z_n(z)\to\infty$ descendants have positive limiting mass for all large $n$. Each has an infinite descendant ray by local finiteness, and rays from distinct descendants at the same height are disjoint. This holds simultaneously for all $z$.

Start Wilson's algorithm at a fixed vertex $o$. When the walk first reaches height $n$ at $v_n$, all stacks at heights $n$ and above are still unused. This visit occurs almost surely by transience. With probability at least $\prod_{j\ge n}C_j/S_j-\delta_n\to1$, both $U_{v_n}>0$ and the first-arrow path from $v_n$ rises forever. Then $v_n$ lies on the loop-erasure from $o$, and its descendant rays survive cycle popping. Thus the wired tree of $o$ almost surely has infinitely many ends. Countability and equivalence give the assertion.
\end{remark}

\section{Total variation and further boundary values}\label{sec:extensions}
\subsection{Arbitrarily small total variation}
For two probability measures $\alpha$ and $\beta$ on the same measurable space, we define their total variation distance by
\[
\|\alpha-\beta\|_{\rm TV}=\sup_A|\alpha(A)-\beta(A)|,
\]
where the supremum is taken over all measurable sets $A$.

In this subsection, we show that the free and wired uniform spanning forest measures $\nu$ and $\mu$ can be different but mutually absolutely continuous, with $\|\mu-\nu\|_{\rm TV}$ arbitrarily small. \smallskip

We consider a sequence of networks constructed as follows. For each $k\ge2$, let $G_k$ be a network consisting of two
rails $H^+$ and $H^-$. At each height $n\ge k$, let
$L_n^+$ and $L_n^-$ be disjoint sets of $m_n$ vertices, where
\[
C_n=2^{n^2},\qquad m_n=C_n^2.
\]
Each vertex in $L_n^\pm$ is connected to every vertex in
$L_{n+1}^\pm$, with conductance $C_n/(m_nm_{n+1})$ per edge.
Moreover, every vertex in $L_n^+$ is connected to every vertex
in $L_n^-$, with conductance $B_n/m_n^2$ per edge, where
$B_k=1$ and $B_n=2^{-n}$ for $n>k$.
Equivalently, delete levels $0,\ldots,k-1$ from $G_{\mathrm r}$ and change the remaining rung conductances as above.

As in Lemma~\ref{lem:GrHD-dimension}, $\dim \HD(G_k)=2$ for each $k\ge2$, so $\mu\ne\nu$.

\begin{proposition}\label{prop:tv-explicit}
On $G_k$, $\nu$ and $\mu$ are distinct and mutually absolutely continuous. Moreover, there exists a constant $K>0$, independent of $k$, such that
\[
0<\|\nu-\mu\|_{\rm TV}\le K2^{-k}.
\]
\end{proposition}
\begin{proof}
The proof of Section~\ref{sec:rungs} applies to $G_k$, since $\sum_{j\ge k}B_j<\infty$ and $m_jB_j/S_j\to\infty$ as $j\to\infty$. We use the same cycle-popping construction, with $S_k=C_k+1$. At each of the $2m_k$ bottom vertices, the first arrow crosses to the other rail with probability $(C_k+1)^{-1}$, independently. Let $N$ denote the total number of such crossings. Then $N\sim\operatorname{Bin}(2m_k,(C_k+1)^{-1})$. Also, recall that $q_k=C_k/m_k=1/C_k$, so we have
\[
\begin{aligned}
\mathbb E\left|\frac{q_kN}{2}-1\right|
&\le \left|\frac{q_k\mathbb E[N]}{2}-1\right|
+\frac{q_k}{2}\sqrt{\operatorname{Var}(N)}=\left|\frac{q_km_k}{C_k+1}-1\right|
+\frac{q_k}{2}\sqrt{\frac{2m_kC_k}{(C_k+1)^2}}\\
&=\frac{1}{C_k+1}
+\frac{1}{2C_k}\sqrt{\frac{2C_k^3}{(C_k+1)^2}}
\le \frac{1}{C_k}+\frac{1}{\sqrt{2C_k}}
=O(2^{-k}).
\end{aligned}
\]
Conditionally on a specified crossing $x\to y$, it is discarded if the first-arrow path from $y$ does not go upwards forever, or if another bottom crossing shares an endpoint with it. The first event has probability $1-\prod_{j\ge k}C_j/S_j$. If the path from $y$ goes upwards forever, $y$ sends no crossing. A collision then requires one of the remaining $2(m_k-1)$ bottom vertices to send its arrow to $x$ or $y$, an event of probability $1/[m_k(C_k+1)]$ for each such vertex. Therefore
\[
\mathbb P(\text{$x\to y$ is discarded}\mid x\to y)\le1-\prod_{j\ge k}\frac{C_j}{S_j}+\frac{2(m_k-1)}{m_k(C_k+1)}=O(4^{-k}).
\]
The retained crossings have disjoint endpoints.

For each bottom vertex $z$, Lemma~\ref{lem:descendants} gives
\[
\mathbb E|U_z-q_k|=O(q_k2^{-k}).
\]
The same estimate holds conditionally on any specified bottom crossing, since the descendant counts depend only on arrows at heights greater than $k$. For each retained crossing $x\to y$, the two descendant families are joined inside $V_n$, as in Section~\ref{sec:rungs}. Their common component contains at least $Z_n(x)$ and $Z_n(y)$ vertices on the respective rails at height $n$. Hence, by the definition
of $A_n$, its contribution is at least
\[
q_n\frac{Z_n(x)Z_n(y)}{Z_n(x)+Z_n(y)}
\ge \frac12\min\{q_nZ_n(x),q_nZ_n(y)\}.
\]
Here we use the convention $0/0=0$. If several retained crossings belong to the same component,
their lower bounds can still be added. Indeed, the descendant
families of distinct bottom vertices are disjoint, and for
$a_i,b_i\ge0$,
\[
\min\{a_1+a_2,b_1+b_2\}
\ge \min\{a_1,b_1\}+\min\{a_2,b_2\}.
\]
Consequently, by \eqref{eq:rung-stat},
\[
A_n\ge\frac{q_n}{2}
\sum_{\text{retained }x\to y}
\min\{Z_n(x),Z_n(y)\}.
\]
Letting $n\to\infty$, we obtain
\[
A_\infty\ge\frac12
\sum_{\text{retained }x\to y}
\min\{U_x,U_y\}.
\]
It follows that
\[
\begin{aligned}
(1-A_\infty)_+
\le
\left|1-\frac{q_k}{2}N_{\rm retained}\right|+\frac12\sum_{\text{all crossings }x\to y}
\left[
(q_k-U_x)_+ +(q_k-U_y)_+
\right],
\end{aligned}
\]
where $N_{\rm retained}$ is the number of retained crossings. Taking expectations and using the preceding estimates, together with $q_k\mathbb E N=2q_km_k/(C_k+1)\le2$, yields
\[
\mathbb E_\mu[(1-A_\infty)_+]=O(2^{-k}).
\]
Finally, since $D=R_*A_\infty$ and
$R_*\ge(1+2^{-k})^{-1}$, we obtain
\begin{equation*}
\|\nu-\mu\|_{\rm TV}
=\mathbb E_\mu[(1-D)_+]
\le 2^{-k}+\mathbb E_\mu[(1-A_\infty)_+]
=O(2^{-k}).\qedhere
\end{equation*}
\end{proof}

\begin{remark}
For every $\varepsilon>0$, one can also construct a network with distinct equivalent laws $\mu,\nu$ for which
\[
H(\nu\mid\mu)+H(\mu\mid\nu)<\varepsilon,
\qquad H(\alpha\mid\beta)=\int\log\!\left(\frac{d\alpha}{d\beta}\right)\,d\alpha.
\]
\end{remark}

\begin{remark}
A short conditioning argument also gives examples with arbitrarily small total variation. On $G_{\mathrm r}$ let $D=d\nu/d\mu$ and $D_n=\mathbb E_\mu[D\mid\mathcal F_n]$. For each positive-probability atom $f$ of $\mathcal F_n$, write $\mu_f,\nu_f$ for the conditional laws. On $f$ their density ratio is $D/D_n$, so
\[
\sum_f\nu(f)\,\|\nu_f-\mu_f\|_{\rm TV}
=\tfrac12\mathbb E_\mu|D-D_n|\longrightarrow0.
\]
Given $\varepsilon>0$, choose $n$ and $f$ with $\|\nu_f-\mu_f\|_{\rm TV}<\varepsilon$. Contract the present edges of $f$ and delete its absent edges. Every observed component meets the top layer, since wired trees are infinite, so the resulting network is connected. By the spanning-tree contraction and deletion rule in finite exhaustions, its wired and free laws are $\mu_f$ and $\nu_f$ on the remaining edges. They are equivalent. A trial function equal to zero on one rail tail and one on the other has finite energy since the rung conductances are summable. The truncation argument of Lemma~\ref{lem:GbHD-dimension} therefore gives a finite-energy harmonic function with these distinct limits. Thus $0<\|\nu_f-\mu_f\|_{\rm TV}<\varepsilon$. Proposition~\ref{prop:tv-explicit} gives an explicit network and rate.
\end{remark}

\subsection{Higher-dimensional harmonic boundary}
The two-rail example extends to networks with distinct equivalent forest laws for which $\HD/\mathbb R$ has any prescribed positive finite dimension, or countably infinite Hilbert dimension.
For dimension $r$, take a common rail $0$ and auxiliary rails $j=1,\ldots,r$ (all $j\ge1$ in the infinite case). Keep the longitudinal conductances and layer sizes from \eqref{eq:parameters}. The common rail starts at height $0$ and rail $j$ starts at $k_j=(j+10)^2$. At every height $n\ge k_j$, join rail $j$ to the common rail by a complete bipartite rung whose total conductance $B_{j,n}$ is given by
\[
 \beta_j=2^{-j},\qquad B_{j,k_j}=\beta_j,\qquad
 B_{j,n}=\beta_j2^{-n}\ \hbox{ for }n>k_j.
\]
There are no other edges.

Each auxiliary rail contributes one independent harmonic boundary value. For the forest comparison, the auxiliary rail ends are released from the wired boundary one at a time. In the countable case the starting heights $k_j$ make the errors in these successive comparisons summable. We defer the details to a separate treatment.

\section{Questions and further directions}
In this section, we list some open questions we plan to investigate in future works.
\begin{enumerate}[leftmargin=*,label=\arabic*.,itemsep=.6ex]
\item \textit{Can strict absolute continuity go the other way?}
Is there a network with $\dim(\HD/\mathbb R)=1$ on which $\mu\ll\nu$ but $\nu\not\ll\mu$? Can the strict relation in Theorem~\ref{thm:main}(i) occur on a proper plane network with $\dim(\HD/\mathbb R)=1$ and locally finite dual? Planar duality would then reverse the direction of absolute continuity on the dual network, with reciprocal conductances \cite[Theorem~12.2]{BLPS}.

\item \textit{How many ends must the forest components have?}
Suppose the two laws are distinct and equivalent and $\dim(\HD/\mathbb R)=1$. Must there be a tree with infinitely many ends with positive probability? For each finite $m$, Corollary~\ref{cor:three-ends} gives positive probability of at least $m$ ends in the tree of a fixed vertex.

\item \textit{How slowly can a graph with equivalent laws grow?}
Can one realize Theorem~\ref{thm:main}(ii) on a simple one-ended cubic graph with unit conductances? More sharply, for each $\delta>0$, can one arrange that
$|B(o,R)|=O\bigl(R^2(\log R)^{1+\delta}\bigr)$ at a fixed root $o$? If $|B(o,R)|=O(R^2\log R)$, the Nash--Williams inequality applied to distance cutsets gives a resistance contribution of order at least $1/j$ from the annulus $[2^j,2^{j+1}]$. The walk is then recurrent and the two laws coincide \cite[Chapters~2 and~10]{LP}.
\end{enumerate}


\begin{thebibliography}{10}
\bibitem{BLPS} I. Benjamini, R. Lyons, Y. Peres and O. Schramm.
Uniform spanning forests. \emph{Ann. Probab.} \textbf{29} (2001), 1--65.
\bibitem{Durrett} R. Durrett. \emph{Probability: Theory and Examples}, 5th ed.
Cambridge University Press, Cambridge, 2019.
\bibitem{HL} D. Heicklen and R. Lyons.
Change intolerance in spanning forests. \emph{J. Theoret. Probab.} \textbf{16} (2003), 47--58.
\bibitem{Hutchcroft} T. Hutchcroft. Wired cycle-breaking dynamics for uniform spanning forests. \emph{Ann. Probab.} \textbf{44} (2016), 3879--3892.
\bibitem{LiYu} X. Li and Y. Yu. A zero--one law for swap-invariant events in uniform spanning forests. Preprint (2026), \href{https://arxiv.org/abs/2610.00938}{arXiv:2610.00938}.
\bibitem{LyonsDPP} R. Lyons. Determinantal probability measures.
\emph{Publ. Math. Inst. Hautes \'Etudes Sci.} \textbf{98} (2003), 167--212.
\bibitem{LP} R. Lyons and Y. Peres. \emph{Probability on Trees and Networks}.
Cambridge University Press, Cambridge, 2016.
\bibitem{Pemantle} R. Pemantle. Choosing a spanning tree for the integer lattice uniformly.
\emph{Ann. Probab.} \textbf{19} (1991), 1559--1574.
\bibitem{Shmalo} Y. Shmalo. Free and wired uniform spanning forests can differ without being mutually singular. Zenodo preprint (2026). \href{https://zenodo.org/records/24884832}{doi:10.5281/zenodo.24884832}.
\bibitem{Wilson} D. B. Wilson. Generating random spanning trees more quickly than the cover time.
In \emph{Proceedings of the Twenty-Eighth Annual ACM Symposium on Theory of Computing}, 296--303. ACM, 1996.
\end{thebibliography}
\end{document}